\documentclass[12pt,a4paper]{article}

\usepackage[utf8]{inputenc}
\usepackage[T2A]{fontenc}
\usepackage[english]{babel}
\usepackage[colorlinks=true,linkcolor=blue!64!black,pagecolor=red!64!black,citecolor=green!32!black]{hyperref}
\usepackage{amsmath}
\usepackage{amssymb}
\usepackage{amsthm}
\usepackage{array}
\usepackage{bm}
\usepackage{cite}
\usepackage{color}
\usepackage{dsfont}
\usepackage{enumerate}
\usepackage{epsf}
\usepackage{euscript}
\usepackage{indentfirst}
\usepackage{latexsym}
\usepackage{mathrsfs}
\usepackage{mathtools}
\usepackage{wasysym}
\usepackage{wrapfig}
\usepackage{tikz}
\usepackage{pgf}

\usepackage{pifont}   % \ding{34} = ✂

\newtheorem{theorem}{\indent\bf Theorem}[section]
\newtheorem{corollary}[theorem]{\indent\bf Corollary}
\newtheorem{lemma}[theorem]{\indent\bf Lemma}

\newtheorem{slemma}{\indent\bf Lemma}[theorem]
\newtheorem{example}[theorem]{\indent\bf Example}
\newtheorem{proposition}[theorem]{\indent\bf Proposition}

\def\ShadowBox{
  \begin{tikzpicture}[scale=1.6]
   \draw [fill, black!50, line join = round] (0.75pt,-0.75pt)--(5.75pt,-0.75pt)--(5.75pt,4.25pt)--(5pt,4.25pt)--(5pt,0pt)--(0.75pt,0pt)--cycle;
   \draw [black!45, line join = round] (0.75pt,-0.75pt)--(5.75pt,-0.75pt)--(5.75pt,4.25pt)--(5pt,4.25pt)--(5pt,0pt)--(0.75pt,0pt)--cycle;
   \draw [fill = black!0] (0pt,0pt)--(0pt,5pt)--(5pt,5pt)--(5pt,0pt)--cycle;
  \end{tikzpicture}}

\newlength{\templength}
\newcommand{\defnotion}       [1]       {{\textit{#1\/}}}
\newcommand{\nameKFrame}      [1]       {{\mathfrak{#1}}}
\newcommand{\nameKModel}      [1]       {{\mathfrak{#1}}}
\newcommand{\kframe}          [1]       {\nameKFrame{#1}}
\newcommand{\kbundle}         [1]       {\nameKFrame{#1}}
\newcommand{\kmodel}          [1]       {\nameKModel{#1}}
\newcommand{\bmodel}          [1]       {\nameKModel{#1}}
\newcommand{\kFrame}          [1]       {\nameKFrame{#1}}
\newcommand{\kModel}          [1]       {\nameKModel{#1}}
\newcommand{\cModel}          [1]       {\bm{#1}}

\newcommand{\set}             [1]       {{\left\{ {#1} \right\}}}

\newcommand{\otuple}          [1]       {{\langle{#1}\rangle}}

\newcommand{\formula}         [1]       {{\bm{#1}}}
  \newcommand{\fm}[1]{\formula{#1}}
\newcommand{\logic}           [1]       {{\mathbf{#1}}}
\newcommand{\lang}            [1]       {{\mathcal{#1}}}

\newcommand{\numbers}         [1]       {{\mathds{#1}}}
\newcommand{\numN}                      {\numbers{N}}

\newcommand{\numR}                      {\numbers{R}}

\newcommand{\Pow}                       {\mathop{\mathscr{P}}}
\newcommand{\Powf}                      {\mathop{\mathscr{P}_{\mathit{fin}}}}
\newcommand{\equivalence}               {\leftrightarrow}
  \newcommand{\lra} {\equivalence}
\renewcommand{\iff}                     {\mathrel{{\Longleftrightarrow}}}

\newcommand{\bydef}                     {\mathrel{{\leftrightharpoons}}}

\newcommand{\KFcompletion}[1]{#1^{\mathrm{kf}}}
\newcommand{\NKFcompletion}[1]{#1^{\mathrm{kf}}_{\mathrm{noeth}}}

\newcommand{\NKBcompletion}[1]{#1^{\mathrm{kb}}_{\mathrm{noeth}}}

\newcommand{\ST}       [0]{\mathit{ST}}

\newcommand{\mgrz}[1][p]{\Box(\Box(#1 \to \Box#1) \to #1) \to #1}
\newcommand{\BF}{\fm{bf}}

\newlength{\templengtha}
\newlength{\templengthb}
\newlength{\templengthc}

\newcommand{\tri}{\mathrel{\triangleleft}}

\newcommand{\Serial}{\mathit{Serial}}
\newcommand{\Cone}{\mathit{Cones}}

\newcommand{\Move}{\mathit{Move}}
\newcommand{\Refute}{\mathit{Refute}}

\makeatletter
\newcommand*{\modelbox}[1]{%
  \mathpalette\model@box{#1}}
\def\model@box#1#2{%
  \mathmakebox[\widthof{$\m@th#1\hspace{2pt}\models$}][c]{#2}}

\newcommand*{\mmodels}{\mathrel{{\models}}}
\newcommand*{\cmodels}{\mathrel{{\mid\mkern-2mu\mid\joinrel\Relbar}}}

\newcommand*{\imodels}{\mathrel{{\mid\mkern-2mu\mid\joinrel\relbar}}}
\newcommand*{\bmodels}{\mathrel{{\mid\mkern-2mu\mid\mkern-2mu\mid\joinrel\relbar}}}

\newcommand*{\notshift}{0.00em}
\newcommand*{\nmmodels}{\mathrel{{\kern\notshift\not\kern-\notshift\models}}}
\newcommand*{\nimodels}{\mathrel{{\kern\notshift\not\kern-\notshift\mid\mkern-2mu\mid\joinrel\relbar}}}
\newcommand*{\nbmodels}{\mathrel{{\mid\mkern-2mu\kern\notshift\not\kern-\notshift\mid\mkern-2mu\mid\joinrel\relbar}}}

\newcommand*{\derive}{\mathrel{{\mid\joinrel\relbar}}}
\newcommand*{\nderive}{\mathrel{{\not\mid\joinrel\relbar}}}

\makeatother

\usepackage[auth-sc]{authblk}
\usepackage{enumitem}

\usepackage[a4paper,
            textwidth=6.5in,
            left=2.32cm, %1in,
            right=2.32cm, %1in,
            top=2.25cm, %1.0in,
            bottom=2.25cm %1.0in
           ]{geometry}

\SetEnumitemKey{midsep}{itemsep=0pt}
\setlist{midsep}

\newcounter{\theequation}[section]
\renewcommand{\theequation}{\thesection.\arabic{equation}}

\newcounter{\theequation}[section]
\renewcommand{\theequation}{\thesection.\arabic{equation}}

\newcommand{\delMR}[1]{} %{{\color{red!75!magenta}{#1}}}

\newcommand{\del}[1]{} %{{\color{orange!75!black}{#1}}}
\newcommand{\Rem}[1]{}

\newcommand{\EMark}{\null\linebreak[3]\mbox{~}\nolinebreak\hfill\ShadowBox}
		
\usepackage{tocloft}
\begin{document}
\sloppy

\title{Incompleteness of intuitionistic predicate logic with respect to Kripke bundles over Noetherian frames}
\author{Mikhail~Rybakov}
\affil{Higher School of Modern Mathematics MIPT and HSE University}
\date{}
%%%%%%%%%%%%%%%%%%%%%%%%%%%%%%%%%%%%%%%%%%%%%%%%%%%%%%%%%%%

\maketitle
%%%%%%%%%%%%%%%%%%%%%%%%%%%%%%%%%%%%%%%%%%%%%%%%%%%%%%%%%%%

\begin{abstract}
It is known that $\logic{QS4}$ is a modal companion of $\logic{QInt}$, while the question of whether $\logic{QGrz}$ is a modal companion of $\logic{QInt}$ remains open. Recently, G.\,Bezhanishvili and M.\,Khan showed that the monadic modal logic $\logic{MGrz}$ axiomatizes the one-variable fragment of $\logic{QGrz}$, and that the G\"{o}del translation embeds the one-variable fragment of $\logic{QInt}$ into $\logic{MGrz}$ faithfully; thus, the one-variable fragment of $\logic{QGrz}$ is a modal companion of the one-variable fragment of $\logic{QInt}$. They also noted that completeness of $\logic{QInt}$ with respect to Noetherian Kripke bundles would allow progress on the question of whether $\logic{QGrz}$ is a modal companion of $\logic{QInt}$, but the question of such completeness remains open. The main result of this paper is a proof that $\logic{QInt}$ is not complete with respect to the class of Noetherian Kripke bundles, already in the $\set{\vee,\bot}$-free language with two individual variables, three unary predicate letters, and one binary predicate letter; the proof gives explicit examples of formulas of quantifier depth two. Some related questions are discussed along the way.
\end{abstract}

%%%%%%%%%%%%%%%%%%%%%%%%%%%%%%%%%%%%%%%%%%%%%%%%%%%%%%%%%%%

\tableofcontents

%%%%%%%%%%%%%%%%%%%%%%%%%%%%%%%%%%%%%%%%%%%%%%%%%%%%%%%%%%%
\binoppenalty = 10000
\relpenalty   = 10000

%%%%%%%%%%%%%%%%%%%%%%%%%%%%%%%%%%%%%%%%%%%%%%%%%%%%%%%%%%%
\section*{Introduction}
\addcontentsline{toc}{section}{Introduction}
\setcounter{equation}{0}
\label{sec:intro}
%%%%%%%%%%%%%%%%%%%%%%%%%%%%%%%%%%%%%%%%%%%%%%%%%%%%%%%%%%%

It is known that the intuitionistic propositional logic $\logic{Int}$ is embedded via the G\"{o}del translation~\cite{Goedel:1933} into every modal propositional logic between $\logic{S4}$ and $\logic{Grz}$~\cite{McKinseyTarski:1948, Grzegorczyk:1967, Blok:1976, Esakia:1976, Esakia:1979} (see also \cite{ChZ}). This is not hard to understand from Kripke semantics: $\logic{Int}$ is complete both with respect to the class of $\logic{S4}$-frames and with respect to the class of $\logic{Grz}$-frames, and the G\"{o}del translation essentially explains, in terms of the modal language, what the truth of intuitionistic formulas in intuitionistic Kripke models means. With predicate logics, the situation is more complicated, richer, and more interesting. For example, many predicate logics are Kripke incomplete even when their propositional fragments are Kripke complete, which, first, partially deprives us of a convenient tool for studying predicate logics (namely, Kripke semantics itself), and, second, often means that some properties of propositional logics or relationships between propositional logics do not carry over to the predicate case (i.e., their analogues for the corresponding predicate logics fail).

We will touch upon questions of the relationship between superintuitionistic predicate logics and modal predicate logics via the G\"{o}del translation. It is known~\cite{RasiowaSikorski:1953}, and not hard to show, that $\logic{QInt}$ is embedded via this translation into $\logic{QS4}$, while the question of whether $\logic{QInt}$ is embedded into $\logic{QGrz}$ via the same translation remains open:
in \cite{BezhanishviliCarai:2025} it was shown that the results of \cite{Pankratyev1989, Naumov1991} on the embedding of $\logic{QInt}$ into $\logic{QGrz}$ are incorrect.\footnote{The arguments themselves are correct; they were merely based on the use of a previously published assertion that turned out to be false.} Nevertheless, for some nontrivial fragments of the intuitionistic predicate language, the G\"{o}del translation provides such an embedding of $\logic{QInt}$ into $\logic{QGrz}$~\cite{Bezh:2026}. 
In~\cite{Bezh:2026}, the question is raised whether $\logic{QInt}$ is complete with respect to Noetherian bundles: a positive answer could yield progress on the problem of the embedding of $\logic{QInt}$ into $\logic{QGrz}$.
Using a modification of the construction from~\cite{MR:2026:APAL}, we will show that no such completeness holds. Along the way, other results relevant to the subject will also be presented, in particular, a short proof will be given of the incompleteness of $\logic{QInt}$ with respect to the class of Noetherian Kripke frames, different from D.\,Skvortsov's proof~\cite{Skvortsov:2006}. Perhaps this will help clarify the relationship between $\logic{QInt}$ and $\logic{QGrz}$.

%%%%%%%%%%%%%%%%%%%%%%%%%%%%%%%%%%%%%%%%%%%%%%%%%%%%%%%%%%%
\section*{Behind the scenes: a guide to deriving the results}
\addcontentsline{toc}{section}{Behind the scenes: a guide to deriving the results}
\setcounter{equation}{0}
\label{sec:guide}
%%%%%%%%%%%%%%%%%%%%%%%%%%%%%%%%%%%%%%%%%%%%%%%%%%%%%%%%%%%

The idea of writing this section occurred to the author only after the main text of the paper had been written. The paper turned out to be longer than expected, although the route leading to the main technical result can be described quite briefly: it suffices to perform certain operations on certain previously published constructions. The reader already familiar with \cite{MR:2026:APAL} (or its preprint \cite{MR:2025:APAL:arXiv}) and with \cite{Montagna:1984} can do this without further assistance. We briefly explain how the technical part yielding the main result can be extracted from these papers.

The paper \cite{MR:2026:APAL} describes how to reduce an undecidable tiling problem to the refutability problem for intuitionistic predicate formulas with two variables in the class of linear Kripke frames that determines the predicate superintuitionistic G\"{o}del--Dummett logic $\logic{QLC}$. Neither the restriction to two variables nor the nature of the tiling problem matters here---these are merely technical points relevant to the results in~\cite{MR:2026:APAL}. What matters is that the formulas arising in~\cite{MR:2026:APAL} are structured in such a way that their refutation on a frame requires an infinite ascending chain of worlds (which is then used to simulate the correctness of the tiling). Now, if we take a particular tiling problem for which there exists a correct tiling of the grid $\numN\times\numN$, then we obtain a concrete formula that is refuted on an intuitionistic frame and at the same time requires an infinite ascending chain of worlds. A special feature of such formulas is that their refutation requires an infinite chain not only in the class of linear frames but also in the class of all intuitionistic Kripke frames. Moreover, this effect persists for intuitionistic Kripke bundles as well. Thus, one can simply take these formulas and verify the claims just made about them (this question was not investigated in~\cite{MR:2026:APAL}). This yields an example of a formula that separates the intuitionistic logic $\logic{QInt}$ from the logic of all Noetherian Kripke bundles (and also $\logic{QInt}$ from the logic of all Noetherian Kripke frames). The only caveat is that this requires some effort, since the formulas in~\cite{MR:2026:APAL} are rather involved; significantly simpler formulas are presented in Sections~\ref{sec:reverseTQGrz-QInt} and~\ref{sec:KBQInt-vs-QInt}.

The paper \cite{Montagna:1984} contains a completeness theorem for the G\"{o}del--L\"{o}b predicate logic $\logic{QGL}$ with respect to a certain class of transitive Kripke models. These models may be defined on frames that are not necessarily Noetherian, yet their specific structural features still prevent formulas derivable in $\logic{QGL}$ from being refuted. It also specifies an explicit condition that these models must satisfy. One may conjecture that an analogous condition can be obtained for reflexive-transitive models of the Grzegorczyk predicate logic $\logic{QGrz}$. Indeed, this is the case: the condition is described explicitly in Section~\ref{sec:QGrz-completeness}, and it yields a completeness theorem for $\logic{QGrz}$ with respect to a special class of reflexive-transitive models. This completeness theorem makes it possible to separate from $\logic{QGrz}$ the formulas not derivable in it, which is done for the G\"{o}del translations of the intuitionistic formulas mentioned above (i.e., those presented in Sections~\ref{sec:reverseTQGrz-QInt} and~\ref{sec:KBQInt-vs-QInt}). The only complication is that the proof that the constructed models have the required property necessitated the use of the technique of standard translations and of Ehrenfeucht--Fra\"{\i}ss\'{e} games (Sections~\ref{sec:QGrz-vs-KFGrz} and~\ref{sec:hope}).

If, however, the reader is not familiar with the papers \cite{MR:2026:APAL} and \cite{Montagna:1984}, then studying the exposition below should be easier than following the route described above.
All necessary definitions will be given, except those relating to classical logic: namely, the technique of standard translations of modal predicate formulas into classical ones~\cite{Benthem:1985,MR:2000,GShS} and the method of Ehrenfeucht--Fra\"{\i}ss\'{e} games~\cite{Ehrenfeucht:1961,Fraisse:1954}.

%%%%%%%%%%%%%%%%%%%%%%%%%%%%%%%%%%%%%%%%%%%%%%%%%%%%%%%%%%%
\section{Syntax and Kripke frames with domains}
\setcounter{equation}{0}
\label{sec:syntax-semantics}
%%%%%%%%%%%%%%%%%%%%%%%%%%%%%%%%%%%%%%%%%%%%%%%%%%%%%%%%%%%

We begin by fixing the notation we shall use. Below, we refer to $\numN$ as the set of nonnegative integers. For every $k,m\in\numN$, let $k\numN+m$ be the set $\set{kn+m : n\in\numN}$. Also, for $k\in\numN$, let $[k,\infty)$ be the set $\set{n\in\numN : n\geqslant k}$, and for $k,m\in\numN$, let $[k,m]$ be the set $\set{n\in\numN : k\leqslant n\leqslant m}$.
If $P$ is a predicate letter, then $|P|$ is its arity; if $\bm{x}$ is a finite list of elements of some set, then $|\bm{x}|$ is the number of elements of this list. Let $\Pow(X)$ be the set of all subsets of the set $X$, and let $\Powf(X)$ be the set of all finite subsets of the set~$X$.

We assume that a \defnotion{predicate modal language} contains countably many individual variables; countably many predicate letters of every arity; the constant $\bot$; the binary connectives $\wedge$, $\vee$, $\to$; the unary modal connective $\Box$; and the quantifier symbols~$\exists$ and~$\forall$. Formulas as well as the symbols $\neg$, $\leftrightarrow$, and $\Diamond$ are defined in the usual way.
When parentheses are omitted, $\neg$, $\Box$, $\Diamond$, $\forall x$, and $\exists x$ are assumed to bind tighter than $\wedge$ and $\vee$, which are assumed to bind tighter than $\to$ and~$\leftrightarrow$.

We assume that the \defnotion{intuitionistic predicate language} and the \defnotion{classical predicate language} coincide and are the $\Box$-free fragments of the modal predicate language.

We shall make little use of classical models.
We only note that if $g$ is an assignment of individual variables in a classical model $\cModel{M}$ and $\varphi$ is a classical formula, then the notation $\cModel{M}\cmodels^g\varphi$ means that $\varphi$ is true in $\cModel{M}$ under the assignment~$g$. We denote the classical predicate logic by $\logic{QCl}$.

Here, by a \defnotion{modal predicate logic} we understand any set of modal formulas containing $\logic{QCl}$, as well as the formulas of the form $\Box (\varphi \to \psi) \to (\Box \varphi \to \Box \psi)$, and closed under Substitution, Modus Ponens, Generalization, and Necessitation.\footnote{For details, consult~\cite[Definition~2.6.1]{GShS}.} We denote the smallest (in the above sense) modal predicate logic by $\logic{QK}$.
If $L$ is a modal predicate logic and $\varphi$ a formula, $L \oplus \varphi$ denotes the smallest modal predicate logic containing $L \cup \{\varphi\}$. 
We denote by $\BF$ the \defnotion{Barcan formula}, i.e., the formula $\forall x\, \Box P(x) \to \Box \forall x\, P(x)$, where $P$ is a unary predicate letter. If $L$ is a modal predicate logic, $L\mathbf{.bf}$ denotes $L \oplus \BF$.

Let $\fm{la} = \Box(\Box p\to p)\to \Box p$ and $\fm{grz} = \mgrz$, where $p$ is a proposition letter (i.e., nullary predicate letter); $\fm{la}$ is known as the L\"{o}b axiom and $\fm{grz}$ is known as the Grzegorczyk formula. We define the logics with which we shall be concerned: 
$$
\begin{array}{lcl@{\hspace{.32em}}c@{\hspace{.32em}}l}
\logic{QK4}    & = & \logic{QK}   & \oplus & \Box p\to \Box\Box p; \\
\logic{QS4}    & = & \logic{QK4}  & \oplus & \Box p\to p; \\
\logic{QGL}    & = & \logic{QK4}  & \oplus & \fm{la}; \\
\logic{QGrz}   & = & \logic{QS4}  & \oplus & \fm{grz}; \\
\logic{QGrz.2} & = & \logic{QGrz} & \oplus & \Diamond\Box p\to\Box\Diamond p; \\
\logic{QGrz.3} & = & \logic{QGrz} & \oplus & \Box(\Box p\to q)\vee\Box(\Box q\to p). \\
\end{array}
$$
The logics $\logic{QGL}$ and $\logic{QGrz}$ are the G\"{o}del--L\"{o}b and Grzegorczyk predicate logics, respectively; for details, see~\cite{GShS}.

We use Kripke semantics to interpret formulas and logics.
A \defnotion{Kripke frame} is a tuple $\kframe{F} = \otuple{W,R}$, where $W$ is a non-empty set of \defnotion{possible worlds} and $R$ is a binary \defnotion{accessibility relation} on~$W$; if $w R w'$, we say that $w'$ is \defnotion{accessible} from $w$ or that $w$ \defnotion{sees} $w'$. 
A \defnotion{frame with domains} is a tuple $\kframe{F}_D=\otuple{W,R,D}$, where $\otuple{W,R}$ is a Kripke frame and $D$ is a family $\set{D_w : w\in W}$ of non-empty subsets of some set, satisfying the expanding domain condition, i.e., for every $w,w'\in W$,
$$
\begin{array}{lcl}
wRw' & \Longrightarrow & D_w \subseteq D_{w'}.
\end{array}
$$
Such frames are called frames with expanding domains; we shall call them \defnotion{e\nobreakdash-frames}. We write $W^R$ and $W^R_D$ rather than $\otuple{W,R}$ and $\otuple{W,R,D}$, respectively. We denote the union of the domains of all worlds of the frame $W^R_D$ by $D^\ast$, and call it the \defnotion{domain} of $W^R_D$.
We also consider frames with a constant domain, i.e., those satisfying the stronger condition $D_w = D_{w'}$, for every $w,w'\in W$ such that $wRw'$;
we call such frames \defnotion{c-frames}, and if all domains of the c-frame $W^R_D$ are equal to $X$, we write $W^R_X$.

A \defnotion{Kripke model} is a tuple $\kModel{M} = \otuple{W^R_D,I}$, where $W^R_D$ is an e\nobreakdash-frame and $I$ is the \defnotion{interpretation of predicate letters} in $W^R_D$, i.e., a 
family of classical interpretations $\set{I_w : w\in W}$ of predicate letters in the domains of the worlds of the frame $W^R_D$; namely, if $P$ is an \mbox{$n$-ary} predicate letter, then  $I_w(P)\subseteq D_w^n$.
An \defnotion{assignment} in a Kripke model is a function $g$ associating with every individual variable $x$ an element $g(x)$ of the domain of the underlying e\nobreakdash-frame (i.e., the union of the domains of the worlds). We write $g' \stackrel{x}{=} g$ if the assignment $g'$ differs from the assignment $g$ in at most the value of~$x$; in this case $g'$ is called an \defnotion{$x$-variation} of~$g$. We call an assignment $g$ $w$-suitable if $g(x)\in D_w$ for every variable~$x$.

The truth of a formula $\varphi$ at a world $w$ of a model $\kModel{M} = \otuple{W^R_D,I}$ under an assignment $g$ is defined recursively:
%%%%%%%%%%%%%%%%%%%%%%%%%%%%%%%%%%%%%%%%%%%%%%%%%%%%%%%%%%%%%%%%%%%%%%
\settowidth{\templength}{\mbox{$\kModel{M},w\models^g\varphi'$ and $\kModel{M},w\models^g\varphi''$;}}
\settowidth{\templengtha}{\mbox{$w$}}
\settowidth{\templengthb}{\mbox{$\kModel{M},w\models^{h}\varphi'$, for every assignment $h$ such that}}
\settowidth{\templengthc}{\mbox{$\kModel{M},w\models^g P(x_1,\ldots,x_n)$}}
%%%%%%%%%%%%%%%%%%%%%%%%%%%%%%%%%%%%%%%%%%%%%%%%%%%%%%%%%%%%%%%%%%%%%%
$$
\begin{array}{lcl}
\kModel{M},w\models^g P(x_1,\ldots,x_n)
  & \bydef
  & \mbox{$\langle g(x_1),\ldots,g(x_n)\rangle \in I_w(P)$,} \\
\end{array}
$$
\mbox{where $P$ is an $n$-ary predicate letter;}
%%%%%%%%%%%%%%%%%%%%%%%%%%%%%%%%%%%%%%%%%%%%%%%%%%%%%%%%%%%%%%%%%%%%%%
\settowidth{\templength}{\mbox{$\kModel{M},w\models^g\varphi'$ and $\kModel{M},w\models^g\varphi''$;}}
\settowidth{\templengtha}{\mbox{$w$}}
\settowidth{\templengthb}{\mbox{$\kModel{M},w\models^{g}\varphi'\to\varphi''$}}
\settowidth{\templengthc}{\mbox{$\kModel{M},w\models^g P(x_1,\ldots,x_n)$}}
%%%%%%%%%%%%%%%%%%%%%%%%%%%%%%%%%%%%%%%%%%%%%%%%%%%%%%%%%%%%%%%%%%%%%%
$$
\begin{array}{lcl}
\parbox{\templengthc}{{}\hfill\parbox{\templengthb}{$\kModel{M},w \not\models^g \bot;$}}
  \\
\parbox{\templengthc}{{}\hfill\parbox{\templengthb}{$\kModel{M},w\models^g\varphi' \wedge \varphi''$}}
  & \bydef
  & \parbox[t]{\templength}{$\kModel{M},w\models^g\varphi'$ and $\kModel{M},w\models^g\varphi''$;}
  \\
\parbox{\templengthc}{{}\hfill\parbox{\templengthb}{$\kModel{M},w\models^g\varphi' \vee \varphi''$}}
  & \bydef
  & \parbox[t]{\templength}{$\kModel{M},w\models^g\varphi'$\hfill or\hfill $\kModel{M},w\models^g\varphi''$;}
  \\
\parbox{\templengthc}{{}\hfill\parbox{\templengthb}{$\kModel{M},w\models^g\varphi' \to \varphi''$}}
  & \bydef
  & \parbox[t]{\templength}{$\kModel{M},w\not\models^g\varphi'$\hfill or\hfill $\kModel{M},w\models^g\varphi''$;}
  \\
\parbox{\templengthc}{{}\hfill\parbox{\templengthb}{$\kModel{M},w\models^g\Box\varphi'$}}
  & \bydef
  & \mbox{$\kModel{M},\parbox{\templengtha}{$v$}\models^g\varphi'$, for every $v\in R(w)$;}
  \\
\parbox{\templengthc}{{}\hfill\parbox{\templengthb}{$\kModel{M},w\models^g\exists x\,\varphi'$}}
  & \bydef
  & \mbox{$\kModel{M},w\models^{h}\varphi'$, for some $x$-variation $h$ of $g$ with $h(x)\in D_w$;}
  \\
\parbox{\templengthc}{{}\hfill\parbox{\templengthb}{$\kModel{M},w\models^g\forall x\,\varphi'$}}
  & \bydef
  & \mbox{$\kModel{M},w\models^{h}\varphi'$, for every $x$-variation $h$ of $g$ with $h(x)\in D_w$.}
\end{array}
$$

If it is clear from the context which model $\kModel{M}$ is meant, we write simply $w\models^g \varphi$ instead of $\kModel{M},w\models^g \varphi$.
In some cases we shall substitute the value of a variable $x$ in the domain directly into a formula; thus, $w\mmodels P(a)$ means that $w\models^g P(x)$ when $g(x)=a$.

Let $\kModel{M}$, $\kframe{F}_D$, $\kframe{F}$, and $\mathscr{C}$ be a model, an e\nobreakdash-frame, a Kripke frame, and a class of e\nobreakdash-frames, respectively, $w$ a world of $\kModel{M}$, and $\varphi$ a modal formula; 
then define
%%%%%%%%%%%%%%%%%%%%%%%%%%%%%%%%%%%%%%%%%%%%%%%%%%%%%%%%%%%%%%%%%%%%%%%%%%%%%%%%%%
\settowidth{\templength}{\mbox{$\kModel{M},w\models \varphi\hspace{0.96em}$}}
\settowidth{\templengtha}{\mbox{$\kModel{M},w\models^{h}\varphi'$, for every $w$-suitable assignment $g$}}
\settowidth{\templengthb}{\mbox{$w$}}
\settowidth{\templengthc}{\mbox{$\kModel{M}'$}}
%%%%%%%%%%%%%%%%%%%%%%%%%%%%%%%%%%%%%%%%%%%%%%%%%%%%%%%%%%%%%%%%%%%%%%%%%%%%%%%%%%
$$
\begin{array}{rcl}
\parbox{\templength}{{}\hfill$\kModel{M},w\models \varphi$}
  & \bydef
  & \parbox[t]{\templengtha}{$\kModel{M},w\models^g \varphi$, for every $w$-suitable assignment $g$}
  \\
\parbox{\templength}{{}\hfill$\kModel{M}\models \varphi$}
  & \bydef
  & \parbox[t]{\templengtha}{$\kModel{M},\parbox{\templengthb}{$v$}\models^{\phantom{g}} \varphi$, for every world $v$ of $\kModel{M}$;}
  \\
\parbox{\templength}{{}\hfill$\kframe{F}_D\models \varphi$}
  & \bydef
  & \parbox[t]{\templengtha}{$\parbox{\templengthc}{$\kModel{M}'$}\models \varphi$, for every $\kModel{M}'$ based on $\kframe{F}_D$;}
  \\
\parbox{\templength}{{}\hfill$\kframe{F}\models \varphi$}
  & \bydef
  & \parbox[t]{\templengtha}{$\parbox{\templengthc}{$\kModel{M}'$}\models \varphi$, for every $\kModel{M}'$ based on $\kframe{F}$;}
  \\
\parbox{\templength}{{}\hfill$\mathscr{C}\models \varphi$}
  & \bydef
  & \parbox[t]{\templengtha}{$\parbox{\templengthc}{$\kFrame{F}'$}\models \varphi$, for every $\kFrame{F}'\in\mathscr{C}$.}
  \\
\end{array}
$$
If $\mathfrak{S}\models\varphi$, for a structure $\mathfrak{S}$ (a~world, a~model, a~frame, etc.), we say that the formula $\varphi$ is \defnotion{true} or \defnotion{valid} in (on, at)~$\mathfrak{S}$; otherwise, $\varphi$ is \defnotion{false} or \defnotion{refuted} in (on, at)~$\mathfrak{S}$.
These notions, and the corresponding notation, can be extended to sets of formulas, in a natural way: if $X$ is a set of formulas, then $\mathfrak{S}\models X$ means that $\mathfrak{S}\models\varphi$ for every $\varphi\in X$.

Kripke semantics for superintuitionistic logics is defined analogously. A Kripke frame $W^R$ is called \defnotion{intuitionistic} if $R$ is reflexive and transitive; it is often additionally required that $R$ be antisymmetric,\footnote{The presence or absence of this requirement does not change the set of intuitionistic formulas that are true under each of the resulting semantics.} and when we assume this, we shall use the sign~$\leqslant$ instead of $R$. A model $\kmodel{M}=\otuple{W^R_D,I}$ is called \defnotion{intuitionistic} if $W^R_D$ is an intuitionistic e\nobreakdash-frame and $I$ satisfies the \defnotion{heredity condition}: for any $w,w'\in W$, any predicate letter $P$, and any tuple $\bm{a}\in D_w^{|P|}$
$$
\begin{array}{lcl}
\mbox{$wRw'$ and $\bm{a}\in I_w(P)$}
  & \Longrightarrow
  & \bm{a}\in I_{w'}(P).
\end{array}
$$
We define the truth of intuitionistic formulas in intuitionistic models and frames using the \defnotion{G\"{o}del translation} $T$ of intuitionistic formulas into modal ones:
$$
\begin{array}{lcll}
T(P(\bm{x})) & = & \Box P(\bm{x}), & \mbox{where $|\bm{x}| = |P|$;} \\
T(\bot)     & = & \bot; \\
T(\varphi\wedge\psi)  & = & T(\varphi)\wedge T(\psi); \\
T(\varphi\vee\psi)    & = & T(\varphi)\vee T(\psi); \\
T(\varphi\to\psi)     & = & \Box(T(\varphi)\to T(\psi)); \\
T(\exists x\,\varphi) & = & \exists x\,T(\varphi); \\
T(\forall x\,\varphi) & = & \Box\forall x\,T(\varphi). \\
\end{array}
$$
Namely, for an intuitionistic model $\kModel{M}$, a world $w$ of it, and a $w$-suitable assignment, we set
$$
\begin{array}{lcl}
\kModel{M},w\imodels^g\varphi & \bydef & \kModel{M},w\mmodels^g T(\varphi),
\end{array}
$$
and extend the relation $\imodels$ in the natural way to intuitionistic models, frames, and classes of frames, preserving the terminology introduced for the modal case.

We define the \defnotion{intuitionistic predicate logic} $\logic{QInt}$ as the set of intuitionistic predicate formulas valid on the class of all intuitionistic e\nobreakdash-frames. By a \defnotion{superintuitionistic predicate logic} we understand any set of intuitionistic formulas containing $\logic{QInt}$ and closed under Modus Ponens, Generalization, and Substitution.
If $L$ is a superintuitionistic predicate logic and $\varphi$ an intuitionistic formula, $L + \varphi$ denotes the smallest superintuitionistic predicate logic containing $L \cup \{\varphi\}$. 
We denote by $\fm{cd}$ the formula $\forall x\, (P(x)\vee q) \to q\vee \forall x\,P(x)$, where $P$ is a unary predicate letter and $q$ is a proposition letter. If $L$ is a superintuitionistic predicate logic, $L\mathbf{.cd}$ denotes $L + \fm{cd}$.
We define the logics we shall need: 
$$
\begin{array}{lcl@{\hspace{.32em}}c@{\hspace{.32em}}l}
\logic{QKC}    & = & \logic{QInt} & + & \neg p\vee \neg\neg p; \\
\logic{QLC}    & = & \logic{QInt} & + & (p\to q)\vee (q\to p). \\
\end{array}
$$
The propositional fragment of $\logic{QKC}$ is known as the logic of the weak law of the excluded middle, or Yankov's logic\footnote{Sometimes written Jankov's logic.}~\cite{Jankov:1968}, and that of $\logic{QLC}$ as the G\"{o}del--Dummett logic~\cite{Dummett:1959}, or the logic of the class of linear frames; for both $\logic{QKC}$ and $\logic{QLC}$, see also~\cite{GShS}.

If an e\nobreakdash-frame validates a predicate logic $L$ (modal or superintuitionistic), we call it \defnotion{$L$-frame}.
For a logic $L$, define $\KFcompletion{L}$ as the logic determined by the class of $L$-frames. It is well known---see, e.g., \cite[Proposition 3.4.2]{GShS}---that if $\mathscr{C}$ is the class of $L$-frames for a modal logic $L$, then the subclass of all c-frames from $\mathscr{C}$ is the class of $L\mathbf{.bf}$-frames.
Thus, $\KFcompletion{L\mathbf{.bf}} = \KFcompletion{L}\mathbf{.bf}$. Clearly, $L\subseteq \KFcompletion{L}$ and
$$
\begin{array}{lllllll}
\mbox{$L$ is Kripke complete} & \iff & L=\KFcompletion{L}.
\end{array}
$$
The same holds for superintuitionistic logics if $\BF$ is replaced by~$\fm{cd}$.

We shall be interested in the connection between $\logic{QInt}$ and $\logic{QGrz}$. It is well known, and not hard to show, that the $\logic{QGrz}$-frames are precisely those e\nobreakdash-frames whose accessibility relation is a Noetherian partial order, i.e., is reflexive, transitive, antisymmetric, and contains no infinite ascending (in the sense of the corresponding strict order) chains of worlds. 

%%%%%%%%%%%%%%%%%%%%%%%%%%%%%%%%%%%%%%%%%%%%%%%%%%%%%%%%%%%
\section{$\logic{QInt}$ versus $\NKFcompletion{\logic{QInt}}$}
\setcounter{equation}{0}
\label{sec:reverseTQGrz-QInt}
%%%%%%%%%%%%%%%%%%%%%%%%%%%%%%%%%%%%%%%%%%%%%%%%%%%%%%%%%%%

Let $\NKFcompletion{\logic{QInt}}$ be the superintuitionistic predicate logic determined by the class of e\nobreakdash-frames whose accessibility relations are Noetherian.

We will exhibit a formula in the language with one unary predicate letter and two individual variables that does not belong to $\logic{QInt}$, yet is not refuted on any Noetherian e\nobreakdash-frame, i.e., belongs to $\NKFcompletion{\logic{QInt}}$.

Let
$$
\begin{array}{lcl}
\Phi & = & 
\forall x\,
\bigl(
  \forall y\,
  \bigl(
    \forall z\,(Q(y)\to Q(z)) \to Q(y)
  \bigr)
  \to Q(x)
\bigr); 
\smallskip\\
\Phi' & = & 
\forall x\,
\bigl(
  \forall y\,
  \bigl(
    \forall x\,(Q(y)\to Q(x)) \to Q(y)
  \bigr)
  \to Q(x)
\bigr),\phantom{'}
\end{array}
$$
where $Q$ is a unary predicate letter. 
Note that $\Phi$ and $\Phi'$ are equivalent in $\logic{QInt}$; therefore, all
semantic properties of these formulas are the same. We will state them for
$\Phi$, which is more convenient to read, and apply them to $\Phi'$, which
contains only two individual variables.

Let us construct two frames on each of which $\Phi$ is refuted. Let the function $N\colon \numN\to \Powf(\numN)$ be defined by $N(n) = \set{k\in\numN : k\leqslant n}$, where $n\in\numN$.

\begin{proposition} 
\label{prop:Phi-countermodels}
Both\/ $\numN^{\leqslant}_{\numN}\nimodels\Phi$ and\/ $\numN^{\leqslant}_{N}\nimodels\Phi$.
\end{proposition}

\begin{proof}
For both the frame $\numN^{\leqslant}_{\numN}$ and the frame $\numN^{\leqslant}_{N}$, it suffices to take an interpretation of the predicate letters satisfying
$$
\begin{array}{lcl}
n\imodels Q(k) & \iff & k < n,
\end{array}
$$
where $n\in\numN$ and $k$ is an element of the domain of the world $n$ of the respective frame, i.e., $k\in\numN$ or $k\in N_n$, respectively. Indeed, $n\nimodels \forall z\,(Q(n)\to Q(z))$, since $n+1\nimodels Q(n)\to Q(n+1)$; but then $n\imodels \forall y\,(\forall z\,(Q(y)\to Q(z)) \to Q(y))$ for every $n\in\numN$, and since $n\nimodels Q(n)$, we obtain that $n\nimodels\Phi$.
\end{proof}

Although the domains of the worlds of the frame $\numN^{\leqslant}_{N}$ are finite, the domain of $\numN^{\leqslant}_{N}$ is nevertheless equal to $\numN$ and hence infinite. As we shall now see, it cannot be otherwise: the refutability of $\Phi$ on a frame requires its domain to be infinite. More importantly, refutability of $\Phi$ on a frame implies that the frame is not Noetherian.

\begin{proposition}
\label{prop:infinite-chain}
Let $W^{\leqslant}_D$ be a frame such that $W^{\leqslant}_D\nimodels \Phi$.
Then $D^\ast$ is infinite and $W^{\leqslant}$ is not Noetherian.
\end{proposition}

\begin{proof}
Let $\kModel{M}$ be a model over the frame $W^{\leqslant}_D$ such that $\kModel{M},w^\ast\nimodels\Phi$ for some $w^\ast\in W$.

Since $w^\ast\nimodels\Phi$, there exist $w_0\geqslant w^\ast$
and $a_0\in D_{w_0}$ such that
\begin{equation}
\label{eq:prop:infinite-chain:w0}
w_0\imodels \forall y\,(\forall z\,(Q(y)\to Q(z))\to Q(y))
\quad \mbox{~and~} \quad
w_0\nimodels Q(a_0).
\end{equation}

We show, for any $n\in\numN$, that, given $w_n$ and $a_n\in D_{w_n}$ with
\begin{equation}
\label{eq:prop:infinite-chain:wn}
w_n\imodels \forall y\,(\forall z\,(Q(y)\to Q(z))\to Q(y))
\quad \mbox{~and~} \quad
w_n\nimodels Q(a_n),
\end{equation}
there exist $w_{n+1}>w_n$ and $a_{n+1}\in D_{w_{n+1}}$ with
\begin{equation}
\label{eq:prop:infinite-chain:wn+1}
w_{n+1}\imodels Q(a_n)
\quad \mbox{~and~} \quad
w_{n+1}\nimodels Q(a_{n+1}).
\end{equation}
Indeed, from \eqref{eq:prop:infinite-chain:wn}, it follows that
\begin{equation}
\label{eq:prop:infinite-chain:wn:2}
w_n\nimodels \forall z\,(Q(a_n)\to Q(z));
\end{equation}
otherwise, $w_n\imodels \forall z\,(Q(a_n)\to Q(z))$ together with $w_n\imodels \forall y\,(\forall z\,(Q(y)\to Q(z))\to Q(y))$ would
give $w_n\imodels Q(a_n)$, a contradiction.
It follows from \eqref{eq:prop:infinite-chain:wn:2} that there exist $u\geqslant w_n$,
$b\in D_u$, and $v\geqslant u$ such that
$$
v\imodels Q(a_n)
\quad \mbox{~and~} \quad
v\nimodels Q(b).
$$
Note that $v\ne w_n$ since $v\imodels Q(a_n)$ and $w_n\nimodels Q(a_n)$. Therefore, we may put $w_{n+1}=v$ and $a_{n+1}=b$. Also, $a_{n+1}\ne a_{n}$ since $v\imodels Q(a_n)$ and $v\nimodels Q(a_{n+1})$.
Finally, $w_{n+1}\imodels \forall y\,(\forall z\,(Q(y)\to Q(z))\to Q(y))$ by heredity; hence \eqref{eq:prop:infinite-chain:wn} holds with $n$ replaced by $n+1$, and the step can be iterated.

As a result, \eqref{eq:prop:infinite-chain:w0} and \eqref{eq:prop:infinite-chain:wn+1} show that $W^\leqslant_D$ is not Noetherian and its domain $D^\ast$ is infinite.
\end{proof}

\begin{corollary}
\label{cor:noetherian:1}
The formula $\Phi$ is valid on any Noetherian e\nobreakdash-frame.
\end{corollary}

\begin{corollary}
\label{cor:noetherian:2}
Logic\/ $\logic{QInt}$ is not complete with respect to the class of Noetherian e\nobreakdash-frames, even in the language\/ $\set{\forall, \to, x, y, Q(\cdot)}$.
\end{corollary}

In fact, we obtain stronger consequences.

\begin{corollary}
\label{cor:noetherian:3}
No logic between\/ $\logic{QInt}$ and\/ $\logic{QLC.cd}$ is complete with respect to the class of Noetherian e\nobreakdash-frames, even in the language\/ $\set{\forall, \to, x, y, Q(\cdot)}$.
\end{corollary}

\begin{proof}
It suffices to note that $\Phi\not\in\logic{QLC.cd}$ by Proposition~\ref{prop:Phi-countermodels}, and that $\Phi$ is valid on all Noetherian frames by Corollary~\ref{cor:noetherian:1}.
\end{proof}

Returning to the beginning of the section and to the logic $\NKFcompletion{\logic{QInt}}$, we record the result as the following proposition.

\begin{proposition}
\label{prop:NKFQInt-QInt}
$\logic{QInt}\ne \NKFcompletion{\logic{QInt}}$.
\end{proposition}

\begin{proof}
Follows from Corollary~\ref{cor:noetherian:2}.
\end{proof}

%%%%%%%%%%%%%%%%%%%%%%%%%%%%%%%%%%%%%%%%%%%%%%%%%%%%%%%%%%%
\section{Logic $\KFcompletion{\logic{QGrz}}$}
\setcounter{equation}{0}
\label{sec:KFQGrz-QInt}
%%%%%%%%%%%%%%%%%%%%%%%%%%%%%%%%%%%%%%%%%%%%%%%%%%%%%%%%%%%

It should be clear that $\NKFcompletion{\logic{QInt}}=T^{-1}(\KFcompletion{\logic{QGrz}})$.
Combining this identity with Proposition~\ref{prop:NKFQInt-QInt}, we immediately obtain the following.

\begin{proposition}
The G\"{o}del translation does not embed\/ $\logic{QInt}$ into\/ $\KFcompletion{\logic{QGrz}}$.
\end{proposition}

\begin{proof}
It suffices to note that $T(\Phi)\in \KFcompletion{\logic{QGrz}}$, although $\Phi\not\in\logic{QInt}$.
\end{proof}

In fact, we have proved a stronger statement.

\begin{proposition}
The G\"{o}del translation does not embed any logic between\/ $\logic{QInt}$ and\/ $\logic{QLC.cd}$ into any extension of\/ $\KFcompletion{\logic{QGrz}}$.
\end{proposition}

\begin{proof}
Since $T(\Phi)\in \KFcompletion{\logic{QGrz}}$, we obtain that $T(\Phi)$ belongs to every extension of the logic $\KFcompletion{\logic{QGrz}}$, while $\Phi\not\in\logic{QLC.cd}$.
\end{proof}

In particular, the G\"{o}del translation does not embed the logic $\logic{QInt.cd}$ into the logic $\KFcompletion{\logic{QGrz.bf}}$, the logics $\logic{QKC}$ and $\logic{QKC.cd}$ into the logics $\KFcompletion{\logic{QGrz.2}}$ and $\KFcompletion{\logic{QGrz.2.bf}}$, or the logics $\logic{QLC}$ and $\logic{QLC.cd}$ into the logics $\KFcompletion{\logic{QGrz.3}}$ and $\KFcompletion{\logic{QGrz.3.bf}}$, respectively, although it is well known (and easy to show) that the propositional logics $\logic{Int}$, $\logic{KC}$, and $\logic{LC}$ are embedded via the G\"{o}del translation into $\logic{Grz}$, $\logic{Grz.2}$, and $\logic{Grz.3}$, respectively. But in the propositional case each of these logics is Kripke complete, which is not the case for the predicate logics between $\logic{QGrz}$ and $\logic{QGrz.3.bf}$ \cite{Cresswell:1997} (see also \cite{MR:2001:LI,MR:2024:IGPL}); below we shall also return to the question of their incompleteness.

At this point it would be interesting to determine whether $T(\Phi)\in\logic{QGrz}$: if this were so, we would immediately obtain that the G\"{o}del translation does not embed $\logic{QInt}$ into $\logic{QGrz}$. 
We will show that $T(\Phi)\not\in\logic{QGrz}$; for this we need a tool that
separates the formulas belonging to $\logic{QGrz}$ from those that do not.

%%%%%%%%%%%%%%%%%%%%%%%%%%%%%%%%%%%%%%%%%%%%%%%%%%%%%%%%%%%
\section{Completeness theorem for $\logic{QGrz}$: stabilizing models}
\setcounter{equation}{0}
\label{sec:QGrz-completeness}
%%%%%%%%%%%%%%%%%%%%%%%%%%%%%%%%%%%%%%%%%%%%%%%%%%%%%%%%%%%

Although the logic $\logic{QGrz}$ is not Kripke complete, it is complete with respect to a special class of Kripke models; these are models over $\logic{QS4}$-frames that, in general, need not be Noetherian. The idea of constructing such a class of models is set out in~\cite{Montagna:1984} for the logic $\logic{QGL}$; we merely adapt it to $\logic{QGrz}$, making a small modification.

Let $\kModel{M}=\otuple{W^{R}_D,I}$ be a model over a reflexive-transitive frame $W^{R}$. We call the model $\kModel{M}$ \defnotion{stabilizing}, or an \defnotion{s\nobreakdash-model} for short if, for every $w\in W$, every formula $\varphi$, and every $w$\nobreakdash-suitable assignment~$g$,
\begin{equation}
\label{eq:+QGrz}
\begin{array}{lcl}
w\mmodels^g\neg \varphi
& \Longrightarrow &
\mbox{there exists $u\in R(w)$ such that
$u\mmodels^g \neg \varphi \land \Box(\varphi\to\Box \varphi)$.}
\end{array}
\end{equation}
In other words, every refutation of a formula at $w$ is witnessed at some
successor $u$ of $w$ above which the formula stabilizes.

\begin{proposition}
\label{prop:char}
Let\/ $\kModel{M}=\otuple{W^{R}_D,I}$ be a model over a reflexive-transitive frame\/ $W^{R}_D$.
Then
$$
\begin{array}{lcl}
\kModel{M}\mmodels\logic{QGrz}
& \iff &
\mbox{$\kModel{M}$ is an s-model.}
\end{array}
$$
\end{proposition}

\begin{proof}
We prove each implication of the required equivalence separately.

$(\Leftarrow)$:
Suppose $\kModel{M}$ satisfies \eqref{eq:+QGrz}. We show that $\kModel{M}\models\logic{QGrz}$.

Since $\kModel{M}$ is reflexive-transitive, $\kModel{M}\models\logic{QS4}$.

We show that, for every formula $\varphi$, the formula $\mgrz[\varphi]$ is true at every world of the model.
Suppose this is not so; i.e., for some $w\in W$ and some $w$-suitable assignment $g$,
$$
w\mmodels^g\Box(\Box(\varphi\to\Box \varphi)\to \varphi)
\quad \mbox{~and~} \quad
w\nmmodels^g \varphi.
$$
Since $w\nmmodels^g \varphi$, by \eqref{eq:+QGrz} there exists $u\in R(w)$ such that $u\mmodels^g\neg \varphi$ and $u\mmodels^g\Box(\varphi\to\Box \varphi)$, i.e., $u\nmmodels^g\Box(\varphi\to\Box \varphi)\to \varphi$. But $w\mmodels^g\Box(\Box(\varphi\to\Box \varphi)\to \varphi)$ implies that
$u\mmodels^g\Box(\varphi\to\Box \varphi)\to \varphi$. This is a contradiction.

To conclude, note that Modus Ponens, Generalization, and Necessitation preserve truth in the model. Substitution commutes with each of these rules, so every substitution instance of a derivation is again a derivation; since all substitution instances of the axioms are true (for $\logic{QS4}$ by reflexivity and transitivity, and for $\fm{grz}$ by the argument above), the model validates $\logic{QGrz}$.

$(\Rightarrow)$:
Suppose $\kModel{M}\models\logic{QGrz}$. We show that $\kModel{M}$ satisfies \eqref{eq:+QGrz}.

Assume otherwise. Then there exist $w\in W$, a formula $\varphi$, and a $w$-suitable assignment $g$ with $w\mmodels^g \neg \varphi$, while for every $u\in R(w)$ we have
$u\mmodels^g\neg(\neg \varphi\land\Box(\varphi\to\Box \varphi))$, i.e.,
\begin{equation}
\label{eq:prop:char:1}
u\mmodels^g \neg\varphi\to\neg\Box(\varphi\to\Box \varphi).
\end{equation}

We show that $w\mmodels^g\Box(\Box(\varphi\to\Box \varphi)\to \varphi)$.
Let $v\in R(w)$. If $v\mmodels^g \varphi$, then $v\mmodels^g \Box(\varphi\to\Box \varphi)\to \varphi$ because the conclusion is true.
If $v\mmodels^g\neg \varphi$, then by \eqref{eq:prop:char:1} we obtain that $v\mmodels^g\neg\Box(\varphi\to\Box \varphi)$, and then $v\mmodels^g \Box(\varphi\to\Box \varphi)\to \varphi$ because the premise is false.

Since $\kModel{M}\mmodels\logic{QGrz}$, we have $\kModel{M}\mmodels\mgrz[\varphi]$, whence $w\mmodels^g \varphi$. This contradicts $w\mmodels^g\neg \varphi$.
Therefore, \eqref{eq:+QGrz} holds.
\end{proof}

Proposition~\ref{prop:char} gives a soundness theorem for the logic $\logic{QGrz}$ with respect to the class of s\nobreakdash-models. We now show that $\logic{QGrz}$ is complete with respect to this class. This is almost immediate: if $\varphi\not\in\logic{QGrz}$, then the theory $\set{\neg\varphi}$ is $\logic{QGrz}$-consistent, and one can apply the standard Henkin-style argument to construct a $\logic{QGrz}$-model refuting~$\varphi$; then, by Proposition~\ref{prop:char}, this model satisfies \eqref{eq:+QGrz}, which completes the proof of the completeness theorem.

For the sake of completeness, we give a more detailed argument. The constructions described below follow standard steps that ensure the usual conditions; for this reason, we omit the details of the proofs of the corresponding claims, leaving them to the reader. If the idea set out in the preceding paragraph is entirely clear to the reader and leaves no doubt as to its implementability, then in reading the rest of this section one may confine oneself to the statement of Theorem~\ref{thm:completeness}, skipping its proof (all the more so since below we shall use only Proposition~\ref{prop:char}).

\begin{theorem}\label{thm:completeness}
Logic\/ $\logic{QGrz}$ is complete with respect to the class of s\nobreakdash-models.
\end{theorem}

\begin{proof}
We shall need some standard notions; let us state them briefly.
We extend the modal language by a countable set $C$ of individual constants, modifying the notion of a formula: constants may be substituted into formulas for free occurrences of variables. We call such an extension of the language \defnotion{inessential}. A \defnotion{theory of the logic $L$}, or an \defnotion{$L$-theory}, in the resulting language is any set of closed formulas of that language. A formula $\varphi$ of this language is called \defnotion{$L$-derivable} in a theory $\Gamma$ if there exists an \defnotion{$L$-derivation} of it from $\Gamma$, i.e., a list $\psi_1,\ldots,\psi_k$ of formulas of this language such that each formula $\psi_i$ is a substitution instance of a formula from $L$, belongs to the theory $\Gamma$, or is obtained from preceding formulas of the list by Modus Ponens or Generalization; if $\varphi$ is $L$-derivable from $\Gamma$, we write $\Gamma\derive_{L}\varphi$. A theory $\Gamma$ is called \defnotion{$L$-consistent} if $\Gamma\nderive_L\bot$, and \defnotion{$L$-complete} if, for every closed formula $\varphi$, either $\varphi\in\Gamma$ or $\neg\varphi\in\Gamma$. A complete $L$-consistent theory $\Gamma$ is called \defnotion{Henkin} if, for every closed formula $\exists x\,\psi\in\Gamma$, there exists a constant~$c$ of the language of the theory~$\Gamma$ such that~$[c/x]\psi\in \Gamma$; in what follows, when speaking of Henkin $L$-theories, we assume that they are complete and $L$-consistent.

\begin{slemma} 
\label{lem:henkin}
Every\/ $\logic{QGrz}$-consistent theory in an inessential extension of the modal language is contained in some Henkin theory containing\/ $\logic{QGrz}$.
\end{slemma}

\begin{proof}
Standard.
\end{proof}

Let $\varphi$ be a closed formula with $\varphi\not\in\logic{QGrz}$.
We construct an s\nobreakdash-model having a world at which~$\varphi$ is refuted.

As the worlds of this model we take all finite sequences of natural numbers, i.e., the elements of the set $\omega^{<\omega}$; we set $W = \omega^{<\omega}$. On the set $W$ we define a binary relation $R$ by setting, for $w,w'\in W$,
$$
\begin{array}{lcl}
wRw' & \bydef & \mbox{$w$ is an initial segment of $w'$.}
\end{array}
$$
Then $R$ is reflexive, transitive, and antisymmetric.
Moreover, $W=R(w_0)$, where $w_0$ is the empty sequence.
To each $w\in W$ we assign a countable set $C_w$ of constants, in such a way that for all $w,w'\in W$ the condition
$$
\begin{array}{lcl}
w\ne w' & \Longrightarrow & C_w\cap C_{w'}=\varnothing
\end{array}
$$
holds, and then for each $w\in W$ we set
$$
\begin{array}{lcl}
D_w 
  & = 
  & %\displaystyle
    {\bigcup}\set{C_u : uRw}.
\end{array}
$$
Then it is easy to see that for all $w,w'\in W$
$$
\begin{array}{lcl}
wRw' & \Longrightarrow & D_w \subseteq D_{w'}.
\end{array}
$$
Putting this together, we obtain that $W^R_D$ is a $\logic{QS4}$-frame but not a $\logic{QGrz}$-frame, since it contains infinite ascending $R$-chains of worlds (moreover, $W^R$ has no $R$-maximal elements).

For each $w\in W$, we define the language $\lang{L}_w$ as the inessential extension of the original modal language by the constants of the set $D_w$. We now describe how each world $w\in W$ is assigned a Henkin theory $\Gamma_w$ in the language $\lang{L}_w$ containing $\logic{QGrz}$.

Since $\varphi\not\in\logic{QGrz}$, the theory $\set{\neg \varphi}$ is $\logic{QGrz}$-consistent, and by Lemma~\ref{lem:henkin} it is contained in some Henkin theory $\Gamma$ in the language $L_{w_0}$ containing $\logic{QGrz}$; we set $\Gamma_{w_0} = \Gamma$.

Suppose that a world $w\in W$ has already been assigned a Henkin theory $\Gamma_w$ in the language $\lang{L}_w$ containing $\logic{QGrz}$.
We set
$$
\begin{array}{lcl}
U_w & = & \set{\psi\in \lang{L}_w : \Box \psi \in \Gamma_w}; \\
V_w & = & \set{\psi\in \lang{L}_w : \Box \psi \not\in \Gamma_w}.
\end{array}
$$
It is easy to see that the set $V_w$ is countable, i.e., there is a bijection between $\numN$ and $V_w$, and hence it can be written as
$$
\begin{array}{lcl}
V_w & = & \set{\psi_i : i\in\numN}.
\end{array}
$$

For each $i\in \numN$, there exists a world $w\ast i$ accessible from $w$, with $\lang{L}_{w}\subseteq \lang{L}_{w\ast i}$. Consider the theory 
$$
\begin{array}{lcl}
\Gamma & = & \logic{QGrz}\cup U_w\cup\set{\neg \psi_i}.
\end{array}
$$

\begin{slemma}
The theory\/ $\Gamma$ is\/ $\logic{QGrz}$-consistent.
\end{slemma}

\begin{proof}
Standard.
\end{proof}

Then, by Lemma~\ref{lem:henkin}, there exists a Henkin theory $\Gamma'$ in the language $\lang{L}_{w\ast i}$ extending the theory $\Gamma$; we set $\Gamma_{w\ast i}=\Gamma'$.

Now we define the interpretation $I$ by setting, for each $w\in W$ and each $n$-ary predicate letter $P$,
$$
\begin{array}{lcl}
I_w(P) & = & \set{\bm{c}\in D_w^n : P(\bm{c})\in \Gamma_w},
\end{array}
$$
and we set $\kmodel{M} = \otuple{W^R_D,I}$.

Let $\psi$ be a modal formula, $\bm{x}$ a list of its free variables, and $g$ an assignment of variables in the model $\kModel{M}$. Without loss of generality, we may assume that $\psi$ contains no quantifiers over variables from $\bm{x}$ (if this is not the case, we rename the variables appropriately). We set $\psi^g=[g(\bm{x})/\bm{x}]\psi$.

\begin{slemma}
For every formula $\psi$, every world $w\in W$, and every $w$-suitable assignment $g$,
$$
\begin{array}{lcl}
w\mmodels^g\psi & \iff & \psi^g\in\Gamma_w.
\end{array}
$$
\end{slemma}

\begin{proof}
Standard.
\end{proof}

Note that $\logic{QGrz}\subseteq\Gamma_w$ for every $w\in W$, and hence $\kModel{M}\models\logic{QGrz}$. By Proposition~\ref{prop:char}, the model $\kModel{M}$ satisfies \eqref{eq:+QGrz}. Moreover, $\neg\varphi\in\Gamma_{w_0}$, and hence $w_0\nmmodels\varphi$.
\end{proof}

%%%%%%%%%%%%%%%%%%%%%%%%%%%%%%%%%%%%%%%%%%%%%%%%%%%%%%%%%%%
\section{$\logic{QGrz}$ versus $\KFcompletion{\logic{QGrz}}$}
\setcounter{equation}{0}
\label{sec:QGrz-vs-KFGrz}
%%%%%%%%%%%%%%%%%%%%%%%%%%%%%%%%%%%%%%%%%%%%%%%%%%%%%%%%%%%

Using Proposition~\ref{prop:char}, to show that $\varphi\not\in\logic{QGrz}$, it suffices to exhibit an s\nobreakdash-model in which~$\varphi$ is refuted. We show that $T(\Phi)\not\in\logic{QGrz}$, where $\Phi$ is the formula defined in Section~\ref{sec:reverseTQGrz-QInt}.

Let us indicate an s\nobreakdash-model in which $T(\Phi)$ is refuted. Such a model has already been constructed in the proof of Proposition~\ref{prop:Phi-countermodels}; let us recall its definition.
For every $w\in \numN$, let
$$
\begin{array}{lcl}
I_w(Q) & = & \set{k\in \numN : k < w},
\end{array}
$$
and $I_w(P) = \varnothing$ for $P\ne Q$. Set $\kModel{M}_{\Phi}=\otuple{\numN^{\leqslant}_{\numN},I}$.
According to the proof of Proposition~\ref{prop:Phi-countermodels}, $\kModel{M}_{\Phi},0\nimodels\Phi$, and hence $\kModel{M}_{\Phi},0\nmmodels T(\Phi)$. It remains to show that $\kModel{M}_{\Phi}$ is an s\nobreakdash-model; for this we use the technique of standard translations.

Let $\cModel{M} = \otuple{\numN,<}$ be a model of the classical first-order language. Note that the predicates $=$ and $\leqslant$ are definable in this model:
$$
\begin{array}{lcl}
(x = y) & = & \neg(x<y)\wedge \neg(y<x); \\
(x\leqslant y) & = & \neg(y<x).
\end{array}
$$
Now we show that in $\cModel{M}$ one can express the truth conditions of modal formulas at the worlds of the model~$\kModel{M}_{\Phi}$. Set, for a fresh variable~$x$,
$$
\begin{array}{lcll}
 \ST_x(Q(y)) & = & y < x;\\
 \ST_x(P(\bm{y})) & = & \bot, & \mbox{where $P\ne Q$ and $|\bm{y}|=|P|$;}\\
 \ST_x(\bot) & = & \bot;\\
 \ST_x(\varphi\wedge\psi) & = & \ST_x(\varphi)\wedge\ST_x(\psi);\\ 
 \ST_x(\varphi\vee\psi)   & = & \ST_x(\varphi)\vee\ST_x(\psi);\\ 
 \ST_x(\varphi\to\psi)    & = & \ST_x(\varphi)\to\ST_x(\psi);\\ 
 \ST_x(\forall y\,\varphi)& = & \forall y\,\ST_x(\varphi);\\ 
 \ST_x(\exists y\,\varphi)& = & \exists y\,\ST_x(\varphi);\\ 
 \ST_x(\Box\varphi)       & = & \forall y\,(x\leqslant y\to\ST_y(\varphi)),
   & \mbox{where $y$ is fresh.}\\ 
\end{array}
$$

\begin{lemma}
\label{lem:sec:QGrz-vs-KFGrz:1}
Let $\varphi$ be a modal formula. Then for every $w\in\numN$ and every assignment $g$ in\/ $\kModel{M}_{\Phi}$,
$$
\begin{array}{lcll}
 \kModel{M}_{\Phi},w\mmodels^g \varphi & \iff & \cModel{M}\cmodels^g \ST_w(\varphi).\\ 
\end{array}
$$
\end{lemma}

\begin{proof}
Induction on the construction of $\varphi$.
\end{proof}

Now we prove a lemma on the stabilization of the values of formulas in the model $\cModel{M}$. For this we use Ehrenfeucht--Fra\"{\i}ss\'{e} games~\cite{Fraisse:1954,Ehrenfeucht:1961}.

\begin{lemma}
\label{lem:tail}
Let $\varphi(x,c_1,\ldots,c_k)$ be a classical predicate formula
in the signature of the model $\cModel{M}$, where $c_1,\ldots,c_k\in\numN$ are fixed parameters.
Then there exists $s\in\numN$ such that for all $n,m\geqslant s$,
$$
\begin{array}{lcl}
 \cModel{M}\cmodels\varphi(n,c_1,\ldots,c_k)
 & \iff &
 \cModel{M}\cmodels\varphi(m,c_1,\ldots,c_k).
\end{array}
$$
\end{lemma}

\begin{proof}
Let $c^\ast=\max\{0,c_1,\ldots,c_k\}$.
Take $s=c^\ast+1+2^q$, where $q$ is the quantifier depth of the formula $\varphi$.
Using Ehrenfeucht--Fra\"{\i}ss\'{e} games, we show that for $n,m\in\numN+s$ the structures
$$
 \otuple{\numN,<,c_1,\ldots,c_k,n}
 \quad\text{~and~}\quad
 \otuple{\numN,<,c_1,\ldots,c_k,m}
$$
are indistinguishable by formulas of quantifier depth at most $q$.

In the Ehrenfeucht--Fra\"{\i}ss\'{e} game of $q$ moves, the duplicator can respond identically on the initial segment $[0,c^\ast]$. The elements greater than or equal to the distinguished element $n$ (or, respectively, greater than $m$) form in both cases an order of type $\omega$, so the corresponding tails $[n,\infty)$ and $[m,\infty)$ are isomorphic. Between $c^\ast$ and the distinguished element there remain finite linear orders of lengths $n-c^\ast-1$ and $m-c^\ast-1$; since $n\geqslant s$ and $m\geqslant s$, each of these lengths is at least $2^q$. The standard strategy for the Ehrenfeucht game shows that any two finite linear orders of size at least $2^q$ are indistinguishable in $q$ moves: at each move the duplicator preserves the equality of small gaps and at the same time leaves at least $2^{r-1}$ elements in the corresponding large gaps, where $r$ is the number of remaining moves.

Thus, the duplicator wins the $q$-game, and by the Ehrenfeucht--Fra\"{\i}ss\'{e} criterion, the truth values of the formula $\varphi$ at $x=n$ and at $x=m$ coincide.
\end{proof}

\begin{corollary}\label
{cor:eventual}
Let $\varphi$ be a modal formula. Then, for every assignment $g$ in\/ $\kModel{M}_{\Phi}$, there exists $s\in\numN$ such that for all $n,m\in\numN+s$,
$$
\begin{array}{lcll}
 \kModel{M}_{\Phi},n\mmodels^g \varphi & \iff & \kModel{M}_{\Phi},m\mmodels^g \varphi.\\ 
\end{array}
$$
\end{corollary}

\begin{proof}
Follows from Lemmas~\ref{lem:sec:QGrz-vs-KFGrz:1} and~\ref{lem:tail}.
\end{proof}

\begin{corollary}
\label{cor:plus}
$\kModel{M}_{\Phi}$ is an s\nobreakdash-model.
\end{corollary}

\begin{proof}
It suffices to note that Corollary~\ref{cor:eventual} ensures that \eqref{eq:+QGrz} holds for the model~$\kModel{M}_{\Phi}$.
\end{proof}

\begin{corollary}
\label{cor:TPhi}
$T(\Phi)\not\in\logic{QGrz}$.
\end{corollary}

\begin{proof}
Follows from Proposition~\ref{prop:char}, Corollary~\ref{cor:plus}, and the fact that $\kModel{M}_{\Phi}\nmmodels T(\Phi)$.
\end{proof}

%%%%%%%%%%%%%%%%%%%%%%%%%%%%%%%%%%%%%%%%%%%%%%%%%%%%%%%%%%%
\section{Intuitionistic models and stabilizing models}
\setcounter{equation}{0}
\label{sec:QGrz-suitability}
%%%%%%%%%%%%%%%%%%%%%%%%%%%%%%%%%%%%%%%%%%%%%%%%%%%%%%%%%%%

Note that if in \eqref{eq:+QGrz} we take, instead of arbitrary modal formulas, the G\"{o}del translations of intuitionistic formulas, and take an intuitionistic model as $\kModel{M}$, then we obtain the trivial implication
\begin{equation}
\label{eq:+QGrz-T}
\begin{array}{lcl}
w\mmodels^g \neg T(\varphi)
& \Longrightarrow &
\mbox{there exists $u\in R(w)$ such that}\\
&& 
  \mbox{$u\mmodels^g \neg T(\varphi) \land \Box(T(\varphi)\to\Box T(\varphi))$,}
\end{array}
\end{equation}
since the truth of the formula $T(\varphi)$ is hereditary in reflexive-transitive models. This provides an indirect argument in favour of \eqref{eq:+QGrz} for intuitionistic models.

Nevertheless, it is easy to show that there are intuitionistic Kripke models that do not satisfy \eqref{eq:+QGrz}, and thereby allow one to refute some substitution instance of the formula $\fm{grz}$. Let us give examples of such models.

\begin{example}
\label{ex:1}
\rm
On the frame $\numN^\leqslant_N$, defined in Section~\ref{sec:reverseTQGrz-QInt}, define the interpretation $I$ so that the following equivalence holds for the unary predicate letter $Q$:
$$
\begin{array}{lcl}
n\imodels Q(k) & \iff & \mbox{$n\in 2\numN$ or $k<n$}.
\end{array}
$$
Then the model $\kModel{M}=\otuple{\numN^\leqslant_N,I}$ is intuitionistic and hence satisfies \eqref{eq:+QGrz-T}. We show that $\kModel{M}$ does not satisfy \eqref{eq:+QGrz}. To this end, note that if $n\in 2\numN$, then $n\mmodels\forall x\,Q(x)$, while if $n\in 2\numN+1$, then $n\nmmodels\forall x\,Q(x)$, and hence \eqref{eq:+QGrz} fails for $\varphi=\forall x\,Q(x)$.
\EMark
\end{example} 

Note that Example~\ref{ex:1} makes essential use of expanding domains, and finite ones. Let us give another example, in which the domains of the worlds are infinite and constant.

\begin{example}
\label{ex:2}
\rm
On the frame $\numN^\leqslant_{\numN}$, defined in Section~\ref{sec:reverseTQGrz-QInt}, define the interpretation $I$ so that the following equivalences hold for the unary predicate letters $Q$ and $Q'$:
$$
\begin{array}{lcl}
n\imodels Q\phantom{'}(k) & \iff & \mbox{$k<n$}; \\
n\imodels Q'(k) & \iff & \mbox{$k<2\cdot[n/2]$}, \\
\end{array}
$$
where $[a]$ is the integer part of $a\in\numR$.
Then the model $\kModel{M}=\otuple{\numN^\leqslant_{\numN},I}$ is intuitionistic and satisfies \eqref{eq:+QGrz-T}. To show that $\kModel{M}$ does not satisfy \eqref{eq:+QGrz}, note that if $n\in 2\numN$, then $n\mmodels\forall x\,(Q(x)\lra Q'(x))$, while if $n\in 2\numN+1$, then $n\nmmodels\forall x\,(Q(x)\lra Q'(x))$, and \eqref{eq:+QGrz} fails for $\varphi=\forall x\,(Q(x)\lra Q'(x))$.
\EMark
\end{example} 

Note that in both cases the failure of \eqref{eq:+QGrz} occurs for very simple formulas, and moreover formulas that lie outside the fragment of the intuitionistic predicate language for which it is known~\cite{Bezh:2026} that the G\"{o}del translation embeds the fragment of $\logic{QInt}$ into the logic $\logic{QGrz}$.

%%%%%%%%%%%%%%%%%%%%%%%%%%%%%%%%%%%%%%%%%%%%%%%%%%%%%%%%%%%
\section{Kripke bundle semantics}
\setcounter{equation}{0}
\label{sec:bundles}
%%%%%%%%%%%%%%%%%%%%%%%%%%%%%%%%%%%%%%%%%%%%%%%%%%%%%%%%%%%

We briefly recall the semantics of Kripke bundles~\cite[Section~5.2]{GShS}.
 
Let $\kframe{F}=\otuple{W,R}$ be a Kripke frame, and let $D = \set{D_w : w\in W}$ be a family of non-empty domains assigned to the worlds of the frame $\kframe{F}$. Let also $\rho=\set{\rho_{uv}\in\Pow(D_u\times D_v) : uRv}$ be a family of relations such that, for all $u,v\in W$,
$$
\begin{array}{lcl}
uRv 
  & \Longrightarrow 
  & \mbox{for every $a\in D_u$ there exists $b\in D_v$ such that $a\,\rho_{uv}\,b$.}
\end{array}
$$
Then the tuple $\kbundle{B}=\otuple{\kframe{F},D,\rho}$ is called a Kripke bundle over the frame $\kframe{F}$; in this case $\kframe{F}$ is called the \defnotion{base} of the bundle $\kbundle{B}$, and the set $D_w$, where $w\in W$, is called the \defnotion{fibre} over~$w$.

For brevity, we denote the Kripke bundle $\kbundle{B}=\otuple{\kframe{F},D,\rho}$ over the frame $\kframe{F}=\otuple{W,R}$ by $W^R_{D\rho}$.

Note that in the definition of a Kripke bundle, unlike in that of an e\nobreakdash-frame, there are no requirements on the family of domains $D$ other than non-emptiness. Moreover, any e\nobreakdash-frame $W^R_D$ can be understood as a Kripke bundle $W^R_{D\rho}$, where $\rho$ is the family of identity embeddings, i.e., $\rho_{uv}=\set{(a,a) : a\in D_u}$ whenever $uRv$.

A Kripke bundle $W^R_{D\rho}$ is called \defnotion{intuitionistic} if $R$ is a reflexive-transitive relation, for every $u\in W$ the relation $\rho_{uu}$ is reflexive, and for all $u,v,w\in W$
$$
\begin{array}{lcl}
uRvRw & \Longrightarrow & \rho_{uv}\circ\rho_{vw}\subseteq\rho_{uw}.
\end{array}
$$

In what follows, we shall be interested only in intuitionistic bundles.

We introduce some notation. Let $W^R_{D\rho}$ be a Kripke bundle, $u,v\in W$, and $uRv$. Let also $\bm{a}=(a_1,\ldots,a_n)\in D_u^n$ and $\bm{b}=(b_1,\ldots,b_n)\in D_v^n$. Then
$$
\begin{array}{lcl}
\bm{a}\,\rho^n_{uv}\,\bm{b} 
  & \bydef 
  & \left\{
    \begin{array}{rl} 
    \mbox{$a_k\,\rho_{uv}\,b_k$,} 
      & \mbox{for each }\hfill \mbox{$k\in\set{1,\ldots,n}$;}
    \\
    \mbox{$a_i=a_j$ implies $b_i=b_j$,} 
      & \mbox{for all }\hfill \mbox{$i,j\in\set{1,\ldots,n}$.}
    \end{array}
    \right.
\end{array}
$$

Let $W^R_{D\rho}$ be a Kripke bundle, and suppose that for each $w\in W$ an interpretation $I_w$ of predicate letters in $D_w$ is defined, i.e., $I_w(P)\subseteq D_w^n$ for each $n$-ary predicate letter $P$, and moreover, for all $\bm{a}\in D_u^n$ and $\bm{b}\in D_v^n$ 
$$
\begin{array}{lcl}
\mbox{$\bm{a}\in I_u(P)$ and $\bm{a}\,\rho^n_{uv}\,\bm{b}$}
  & \Longrightarrow 
  & \bm{b}\in I_v(P).
\end{array}
$$
Let $I = \set{I_w : w\in W}$. Then the tuple $\bmodel{M} = \otuple{W^R_{D\rho},I}$ is called a \defnotion{model} over the bundle~$W^R_{D\rho}$.

An assignment in a model over a bundle is a function $g$ associating with every individual variable $x$ an element $g(x)$ of $D^\ast$ (the union of the domains of the worlds). We call $g$ $w$-suitable if $g(x)\in D_w$ for every variable $x$. For $v\in R(w)$, we write $g\rho_{wv}h$ if $h$ is a $v$-suitable assignment such that $g(x)\rho_{wv}h(x)$ for every variable $x$.

We define the truth relation for formulas at a world $u$ of a model $\bmodel{M} = \otuple{W^R_{D\rho},I}$ under an assignment~$g$: 
$$
\begin{array}{lcll}
\bmodel{M},u\bmodels^g P(x_1,\ldots,x_n) 
  & \bydef 
  & \mbox{$\langle g(x_1),\ldots,g(x_n)\rangle \in I_u(P)$,}
  & 
\end{array}
$$
where $P$ is an $n$-ary predicate letter;
$$
\begin{array}{lcl}
\bmodel{M},u \not\bmodels^g \bot; \\
\bmodel{M},u\bmodels^g\varphi' \wedge \varphi''
  & \bydef
  & \mbox{$\bmodel{M},u\bmodels^g\varphi'$ and $\bmodel{M},u\bmodels^g\varphi''$;} \\
\bmodel{M},u\bmodels^g\varphi' \vee \varphi''
  & \bydef
  & \mbox{$\bmodel{M},u\bmodels^g\varphi'$ or $\bmodel{M},u\bmodels^g\varphi''$;} \\
\bmodel{M},u\bmodels^g\varphi' \to \varphi''
  & \bydef
  & \mbox{$\bmodel{M},v\bmodels^h\varphi'$ implies $\bmodel{M},v\bmodels^h\varphi''$, for every $v\in R(u)$}
  \\
  && \hfill\mbox{and every assignment $h$ with $g\rho_{uv}h$;} \\
\bmodel{M},u\bmodels^g\exists x\,\varphi'
  & \bydef
  & \mbox{$\bmodel{M},u\bmodels^{h}\varphi'$, for some $u$-suitable $x$-variation $h$ of $g$;} \\
\bmodel{M},u\bmodels^g\forall x\,\varphi'
  & \bydef
  & \mbox{$\bmodel{M},v\bmodels^{h'}\varphi'$, for every $v\in R(u)$ and every $v$-suitable}
  \\
  && \hfill\mbox{$x$-variation $h'$ of any $h$ with $g\rho_{uv}h$.}
\end{array}
$$
These notions, and the corresponding notation, extend in the natural way to models over bundles, to bundles, and to classes of bundles. If $\bmodel{M}$ is a model over a bundle, then $\bmodel{M}\bmodels\varphi$ means that $\bmodel{M},w\bmodels^g\varphi$ for every world $w$ of $\bmodel{M}$ and every $w$-suitable assignment $g$. If $W^R_{D\rho}$ is a bundle, then $W^R_{D\rho}\bmodels\varphi$ means that $\bmodel{M}\bmodels\varphi$ for every model $\bmodel{M}$ over $W^R_{D\rho}$; and if $\mathscr{C}$ is a class of bundles, then $\mathscr{C}\bmodels\varphi$ means that $W^R_{D\rho}\bmodels\varphi$ for every $W^R_{D\rho}\in\mathscr{C}$.

%%%%%%%%%%%%%%%%%%%%%%%%%%%%%%%%%%%%%%%%%%%%%%%%%%%%%%%%%%%
\section{$\logic{QInt}$ versus $\NKBcompletion{\logic{QInt}}$}
\setcounter{equation}{0}
\label{sec:KBQInt-vs-QInt}
%%%%%%%%%%%%%%%%%%%%%%%%%%%%%%%%%%%%%%%%%%%%%%%%%%%%%%%%%%%

Let $\NKBcompletion{\logic{QInt}}$ be the superintuitionistic predicate logic determined by the class of Kripke bundles whose bases are Noetherian.

We show that $\Phi\not\in\NKBcompletion{\logic{QInt}}$. 
Let
$W=\{w\}$, $R=W\times W$, $D_w=\{a,b,c\}$, and $\rho_{ww} = \set{(a,a),(b,b),(c,c),(a,c),(b,c)}$. It is not hard to verify that $W^R_{D\rho}$ is an intuitionistic Kripke bundle.

\begin{proposition}
\label{prop:Phi:singleton-bundle}
$W^R_{D\rho}\nbmodels\Phi$. 
\end{proposition}

\begin{proof}
Define the interpretation $I_w$ so that the relations $w\nbmodels Q(a)$, $w\nbmodels Q(b)$, and $w\bmodels Q(c)$ hold.
Then it is not hard to see that $\bmodel{M}=\otuple{W^R_{D\rho},I}$ is a model over the bundle~$W^R_{D\rho}$.

A direct check shows that
$w\nbmodels \forall z\,(Q(a)\to Q(z))$,
$w\nbmodels \forall z\,(Q(b)\to Q(z))$,
and
$w\nbmodels \forall z\,(Q(c)\to Q(z))$,
so that
$w\bmodels\forall y\,(\forall z\,(Q(y)\to Q(z))\to Q(y))$.
Finally, since $w\nbmodels Q(a)$, we obtain
$w\nbmodels\forall y\,(\forall z\,(Q(y)\to Q(z))\to Q(y))\to Q(a)$, which implies $w\nbmodels\Phi$.
\end{proof}

\begin{corollary}
$\NKFcompletion{\logic{QInt}}\ne\NKBcompletion{\logic{QInt}}$.
\end{corollary}

\begin{proof}
Follows from Proposition~\ref{prop:Phi:singleton-bundle} and Corollary~\ref{cor:noetherian:1}.
\end{proof}

Although $\Phi$ is an example separating $\NKFcompletion{\logic{QInt}}$ and $\NKBcompletion{\logic{QInt}}$, it does not separate $\logic{QInt}$ and $\NKBcompletion{\logic{QInt}}$; let us construct a formula separating these two logics, thereby giving a negative answer to the question of the completeness of $\logic{QInt}$ with respect to the class of Noetherian Kripke bundles, posed in~\cite{BezhanishviliCarai:2025}.\footnote{Note that the incompleteness of $\logic{QGrz}$ with respect to bundles is known~\cite{IsodaNagaoka:1997}.} For this we use the idea from \cite{MR:2026:APAL}, simplifying the formulas proposed there.

Let $\tri$ be a binary predicate letter, and let $Q$, $Q^-$, $Q^+$ be
unary predicate letters. Set
$$
\begin{array}{lcl}
\Serial & = & \forall x\exists y\,(x\tri y);\\
\Cone   & = & \forall x\forall y\,(x\tri y\to(Q^-(x)\leftrightarrow Q(y)) \wedge
              (Q(x)\leftrightarrow Q^+(y)));\\
\Move   & = & \forall x\,((Q(x)\to Q^-(x))\to(Q^+(x)\to Q(x)));\\
\Refute & = & \forall x\forall y\,(x\tri y\land Q(x)\to Q^-(x)); \\
\hfill\Psi & = & \Serial\land\Cone\land\Move \to\Refute.
\end{array}
$$

The intended meaning of the predicate letters occurring in $\Psi$, as well as of the formulas $\Serial$, $\Cone$, $\Move$, and $\Refute$, can be seen from the countermodel for $\Psi$ that will be constructed in the proof of the following claim.

\begin{proposition} 
\label{prop:Psi-countermodels}
$\numN^{\leqslant}_{\numN}\nimodels\Psi$.
\end{proposition}

\begin{proof}
Define a model over the frame $\numN^{\leqslant}_{\numN}$ so that, for all $n,m,k\in\numN$, the following conditions hold:
$$
\begin{array}{lcl}
n\imodels m\hfill {\tri}\hfill k\phantom{)} & \iff & k=m+1; \\
n\imodels Q\hfill(k) & \iff & k\leqslant n; \\
n\imodels Q^-(k)     & \iff & k\leqslant n-1; \\
n\imodels Q^+(k)     & \iff & k\leqslant n+1. \\
\end{array}
$$
Then it is easy to check that $0\imodels\Serial\land\Cone\land\Move$ and $0\nimodels\Refute$. Consequently, $0\nimodels\Psi$.
\end{proof}

We show that $\Psi$ is valid on the class of Kripke bundles whose bases are Noetherian.

\begin{proposition}
\label{prop:main}
Let $W^{\leqslant}_{D\rho}$ be a Kripke bundle such that $W^{\leqslant}_{D\rho}\nbmodels \Psi$.
Then its base $W^{\leqslant}$ is not Noetherian.
\end{proposition}

\begin{proof}
Let $\bmodel{M}$ be a model over the bundle $W^{\leqslant}_{D\rho}$ such that $\bmodel{M},w^\ast\nbmodels\Psi$ for some $w^\ast\in W$.

Without loss of generality, we may assume that $w^\ast\bmodels\Serial\land\Cone\land\Move$ and $w^\ast\nbmodels\Refute$. 
From the latter condition it follows that there exist $w_0\geqslant w^\ast$ and $a_0,b_0\in D_{w_0}$ such that
\begin{equation}
\label{eq:prop:main:1}
w_0\bmodels a_0\tri b_0,
\quad
w_0\bmodels Q(a_0),
\quad \mbox{and} \quad
w_0\nbmodels Q^-(a_0).
\end{equation}

Since $\rho_{w_0w_0}$ is reflexive, from $\Cone$ and \eqref{eq:prop:main:1} we obtain
\begin{equation}
\label{eq:prop:main:2}
w_0\nbmodels Q(b_0)
\quad \mbox{and} \quad
w_0\bmodels Q^+(b_0),
\end{equation}
whence it follows that $w_0\nbmodels Q^+(b_0)\to Q(b_0)$.
Applying $\Move$, we obtain
$$
w_0\nbmodels Q(b_0)\to Q^-(b_0).
$$
Since $w_0\nbmodels Q(b_0)\to Q^-(b_0)$, there exist $w_1\geqslant w_0$ and
$a_1\in D_{w_1}$ such that $b_0\,\rho_{w_0w_1}\,a_1$,
$w_1\bmodels Q(a_1)$, and $w_1\nbmodels Q^-(a_1)$.
Furthermore, by $\Serial$, there exists $b_1\in D_{w_1}$ with $w_1\bmodels a_1\tri b_1$.
Thus,
\begin{equation}
\label{eq:prop:main:3}
w_1\bmodels a_1\tri b_1,
\quad
w_1\bmodels Q(a_1),
\quad \mbox{and} \quad
w_1\nbmodels Q^-(a_1).
\end{equation}
We show that $w_1\ne w_0$. Suppose this is not the case, and $w_1=w_0$. 
Note that from \eqref{eq:prop:main:1} and \eqref{eq:prop:main:2} it follows that $a_0\ne b_0$.
Since $a_0\,\rho_{w_0w_0}\,a_0$ and $b_0\,\rho_{w_0w_0}\,a_1$, we obtain
$(a_0,b_0)\,\rho^2_{w_0w_0}\,(a_0,a_1)$. Then from $w_0\bmodels a_0\tri b_0$ it follows that
$w_0\bmodels a_0\tri a_1$, and \eqref{eq:prop:main:3} gives $w_0\bmodels Q(a_1)$. Finally, by $\Cone$ we obtain
$w_0\bmodels Q^-(a_0)$, which contradicts \eqref{eq:prop:main:1}. Hence $w_0\ne w_1$.

It remains to note that \eqref{eq:prop:main:3} differs from \eqref{eq:prop:main:1} only in that all indices have been increased by one. Thus, iterating the argument above, we obtain an infinite ascending chain of worlds, which violates Noetherianity.
\end{proof}

\begin{corollary}\label{cor:noeth}
$\logic{QInt}\ne \NKBcompletion{\logic{QInt}}$.
\end{corollary}

Let us state the result obtained more precisely.

\begin{theorem}
Logic\/ $\logic{QInt}$ is not complete with respect to the class of Kripke bundles with a Noetherian base, even in the\/ $\set{\vee,\bot}$-free language with two variables, one binary predicate letter, and three unary predicate letters, allowing formulas of quantifier depth at most two.
\end{theorem}

%%%%%%%%%%%%%%%%%%%%%%%%%%%%%%%%%%%%%%%%%%%%%%%%%%%%%%%%%%%
\section{Hope remains: stabilizing models again}
\setcounter{equation}{0}
\label{sec:hope}
%%%%%%%%%%%%%%%%%%%%%%%%%%%%%%%%%%%%%%%%%%%%%%%%%%%%%%%%%%%

The result obtained establishes only the incompleteness of $\logic{QInt}$ with respect to the class of Kripke bundles with a Noetherian base, but does not settle the question of whether $\logic{QInt}$ is embedded into $\logic{QGrz}$ by the G\"{o}del translation. Nevertheless, if it could be shown that $T(\Psi)$ belongs to $\logic{QGrz}$, we would obtain a negative answer to this question. However, $T(\Psi)\not\in\logic{QGrz}$, and to show this we again use the technique of standard translations.

As in Section~\ref{sec:QGrz-vs-KFGrz}, we turn to the model $\cModel{M} = \otuple{\numN,<}$. Recall that the predicates $=$ and $\leqslant$ are definable in this model; in addition, we shall use the fact that the successor relation, i.e., the relation $y=x+1$, is definable in this model: for example, it is defined by the formula $(x<y) \wedge \neg\exists z\,((x<z) \wedge (z<y))$. We define a translation of modal formulas into classical ones, based on the model described in the proof of Proposition~\ref{prop:Psi-countermodels}. Let $\kModel{M}_{\Psi}$ be the corresponding model. Then $\kModel{M}_{\Psi},0\nimodels\Psi$, and hence $\kModel{M}_{\Psi},0\nmmodels T(\Psi)$. Set, for a fresh variable~$x$,
$$
\begin{array}{lcll}
 \ST_x(Q\phantom{^+}(y)) & = & y \leqslant x;\\
 \ST_x(Q^-(y)) & = & y < x;\\
 \ST_x(Q^+(y)) & = & y \leqslant x+1;\\
 \ST_x(y\tri z) & = & z = y+1;\\
 \ST_x(P(\bm{y})) & = & \bot, & \mbox{where $P\not\in\set{Q,Q^-,Q^+,\tri}$ and $|\bm{y}|=|P|$;}\\
 \ST_x(\bot) & = & \bot;\\
 \ST_x(\varphi\wedge\psi) & = & \ST_x(\varphi)\wedge\ST_x(\psi);\\ 
 \ST_x(\varphi\vee\psi)   & = & \ST_x(\varphi)\vee\ST_x(\psi);\\ 
 \ST_x(\varphi\to\psi)    & = & \ST_x(\varphi)\to\ST_x(\psi);\\ 
 \ST_x(\forall y\,\varphi)& = & \forall y\,\ST_x(\varphi);\\ 
 \ST_x(\exists y\,\varphi)& = & \exists y\,\ST_x(\varphi);\\ 
 \ST_x(\Box\varphi)       & = & \forall y\,(x\leqslant y\to\ST_y(\varphi)),
   & \mbox{where $y$ is fresh.}\\ 
\end{array}
$$

\begin{lemma}
\label{lem:sec:hope:1}
Let $\varphi$ be a modal formula. Then for every $w\in\numN$ and every assignment $g$ in\/ $\kModel{M}_{\Psi}$,
$$
\begin{array}{lcll}
 \kModel{M}_{\Psi},w\mmodels^g \varphi & \iff & \cModel{M}\cmodels^g \ST_w(\varphi).\\ 
\end{array}
$$
\end{lemma}

\begin{proof}
Induction on the construction of $\varphi$.
\end{proof}

\begin{corollary}\label
{cor:eventual:2}
Let $\varphi$ be a modal formula. Then, for every assignment $g$ in\/ $\kModel{M}_{\Psi}$, there exists $s\in\numN$ such that for all $n,m\in\numN+s$,
$$
\begin{array}{lcll}
 \kModel{M}_{\Psi},n\mmodels^g \varphi & \iff & \kModel{M}_{\Psi},m\mmodels^g \varphi.\\ 
\end{array}
$$
\end{corollary}

\begin{proof}
Follows from Lemmas~\ref{lem:sec:hope:1} and~\ref{lem:tail}.
\end{proof}

\begin{corollary}
\label{cor:plus:2}
$\kModel{M}_{\Psi}$ is an s-model.
\end{corollary}

\begin{proof}
It suffices to note that Corollary~\ref{cor:eventual:2} ensures that \eqref{eq:+QGrz} holds for~$\kModel{M}_{\Psi}$.
\end{proof}

\begin{corollary}
\label{cor:TPsi}
$T(\Psi)\not\in\logic{QGrz}$.
\end{corollary}

\begin{proof}
Follows from Proposition~\ref{prop:char}, Corollary~\ref{cor:plus:2}, and the fact that $\kModel{M}_{\Psi}\nmmodels T(\Psi)$.
\end{proof}

%%%%%%%%%%%%%%%%%%%%%%%%%%%%%%%%%%%%%%%%%%%%%%%%%%%%%%%%%%%
\section*{Conclusion}
\addcontentsline{toc}{section}{Conclusion}
\setcounter{equation}{0}
\label{sec:outro}
%%%%%%%%%%%%%%%%%%%%%%%%%%%%%%%%%%%%%%%%%%%%%%%%%%%%%%%%%%%

The main result of the paper is that $\logic{QInt}$ is not complete with respect to the class of Noetherian Kripke bundles. Incompleteness already occurs in the language without $\vee$~and~$\bot$, with two individual variables, one binary and three unary predicate letters, and the separating formula has quantifier depth two. Similarly, $\logic{QInt}$ is not complete with respect to the class of Noetherian frames either, already in the language with one unary predicate letter and two individual variables.

Thus we obtain a negative answer to the question, raised in~\cite{BezhanishviliCarai:2025}, of whether $\logic{QInt}$ is complete with respect to Noetherian bundles, in connection with the problem of whether $\logic{QGrz}$ is a modal companion of $\logic{QInt}$. The question of whether $\logic{QGrz}$ is a modal companion of $\logic{QInt}$ remains open: the results proved give neither an embedding of $\logic{QInt}$ into $\logic{QGrz}$ via the G\"{o}del translation nor a counterexample to such an embedding. In particular, the concrete formulas proposed in the paper do not separate $\logic{QInt}$ from $T^{-1}(\logic{QGrz})$.

Along the way, a new proof is obtained that $\logic{QGrz}$ is Kripke incomplete: the logic of all Noetherian frames strictly contains $\logic{QGrz}$; incompleteness arises already in a very poor fragment: the language with a single unary predicate letter and two individual variables suffices. Moreover, it is shown that the G\"{o}del translation does not embed any logic between $\logic{QInt}$ and $\logic{QLC.cd}$ into any extension of the logic of all Noetherian frames.

In the propositional case the situation is better studied: the logic $\logic{BPL}$ has both $\logic{K4}$ and $\logic{wGrz}$ as modal companions, while the logic $\logic{FPL}$ has $\logic{GL}$ as a modal companion.\footnote{Here, $\logic{BPL}$ and $\logic{FPL}$ are, respectively, the basic and the formal propositional logics~\cite{Visser:1981}, and $\logic{wGrz}$ is the weak Grzegorczyk logic~\cite{Litak:2007}.} It is natural to expect that in the predicate case analogous questions admit answers analogous to those obtained here for $\logic{QInt}$ and $\logic{QGrz}$. 
The author plans to report on logics extending $T^{-1}(\logic{QK4})$ and their modal companions.

%\Rem{%%%%%%%%%%%%%%%%%%%%%%%%%%%%%%%%%%%%%%%%%%%%%%%%%%%%%%
%%%%%%%%%%%%%%%%%%%%%%%%%%%%%%%%%%%%%%%%%%%%%%%%%%%%%%%%%%%
\section*{Left on the cutting-room floor}
\addcontentsline{toc}{section}{Left on the cutting-room floor}
\renewcommand{\thesection}{CR}
\setcounter{theorem}{0}
\setcounter{equation}{0}
\label{sec:left}
%%%%%%%%%%%%%%%%%%%%%%%%%%%%%%%%%%%%%%%%%%%%%%%%%%%%%%%%%%%

There are observations that were not included in the main text of the paper but may be of some interest. They concern results by D.\,Skvortsov \cite{Skvortsov:2006}, some of which followed from earlier constructions of the author; D.\,Skvortsov drew attention to this in a private conversation some twenty-five years ago.

\begin{proposition}
\label{prop:CR:1}
Logic\/ $\NKFcompletion{\logic{QInt}}$ is not recursively enumerable.
\end{proposition}

The result goes back to a discussion with D.\,Skvortsov about the technique for proving the non-enumerability of the logic $\KFcompletion{\logic{QGrz}}$~\cite{MR:2001:LI} (see also~\cite{MR:2024:IGPL}); D.\,Skvortsov noticed how one of the key modal formulas in \cite{MR:2001:LI} should be adjusted so that the proof would work for $\NKFcompletion{\logic{QInt}}$ as well. The corresponding modification was never published by the author, but the technical idea was used later, for example, in~\cite{RShJLC21a}.

Since all $n$-ary predicate letters are simulated in superintuitionistic logics by unary ones~\cite{RShSL25}, and all unary ones by a single unary one~\cite{RSh19SL},\footnote{The corresponding proof of this fact in~\cite{RSh19SL} contains an error~\cite{RSh22SL}, although the constructions and statements themselves are correct; the same simulation is presented correctly, for example, in~\cite{RShJLC21a}.} from Proposition~\ref{prop:CR:1} we obtain that $\NKFcompletion{\logic{QInt}}$ is not recursively enumerable in the language with one unary predicate letter and three individual variables. For the proof one can use only positive formulas,\footnote{The constant $\bot$ can be simulated, for example, by the formula $\forall x\,P(x)$; see~\cite[Section~10.2]{RShSL25}.} so the result persists if the weak law of the excluded middle is added to the logic (see \cite{MR:2024:AiML}); moreover, constancy of domains is irrelevant.
This yields the following theorem.

\begin{theorem}
\label{th:CR:1}
The logics between\/ $\NKFcompletion{\logic{QInt}}$ and\/ $\NKFcompletion{\logic{QKC.cd}}$ are not recursively enumerable in the language with one unary predicate letter and three individual variables.
\end{theorem}

\begin{proof}
Follows from the constructions in \cite{Skvortsov:2006,RSh19SL,MR:2024:AiML}.
\end{proof}

Note that Proposition~\ref{prop:NKFQInt-QInt} follows immediately from Proposition~\ref{prop:CR:1} (or from Theorem~\ref{th:CR:1}). An explicit formula separating $\NKFcompletion{\logic{QInt}}$ and $\logic{QInt}$ can be obtained in this way as well, although it may turn out to be rather cumbersome.

It is natural to expect that an analogue of Proposition~\ref{prop:CR:1} holds for $\NKBcompletion{\logic{QInt}}$ as well; this is a possible topic for future work.

\begin{proposition}
\label{prop:CR:2}
The logics between\/ $\NKFcompletion{\logic{QInt}}$ and\/ $\NKFcompletion{\logic{QLC.cd}}$ are not recursively enumerable.
\end{proposition}

The statement of Proposition~\ref{prop:CR:2} is more general than that of Proposition~\ref{prop:CR:1}; the proof works because, for the proof of Proposition~\ref{prop:CR:1}, the class of linear Noetherian frames suffices. We only note that for logics extending $\NKFcompletion{\logic{QInt}}$ (for example, $\NKFcompletion{\logic{QLC}}$ and $\NKFcompletion{\logic{QLC.cd}}$, as well as other logics containing axioms of fixed finite width), the question of the complexity of their monadic fragments requires further study, since the general methods of \cite{RSh19SL,RShSL25} are not always applicable.

%}% for \Rem{...} %%%%%%%%%%%%%%%%%%%%%%%%%%%%%%%%%%%%%%%%%%

%%%%%%%%%%%%%%%%%%%%%%%%%%%%%%%%%%%%%%%%%%%%%%%%%%%%%%%%%%%

\subsection*{Acknowledgments}
\addcontentsline{toc}{section}{Acknowledgments}

The author is deeply grateful to Valentin Shehtman for the discussions of the
questions addressed in this paper; it was precisely these discussions that
gave rise to it. The author also gratefully remembers the late Alexander
Chagrov (1957--2016), his teacher and scientific supervisor, and the late
Dmitrij Skvortsov (1952--2025). Discussions with them, some twenty-five years
ago, on algorithmic questions in modal and superintuitionistic predicate
logics shaped the author's understanding of the constructions underlying the
short formulas that yield the key counterexamples presented in this paper.

\subsection*{Funding}
\addcontentsline{toc}{section}{Funding}

Support from the Basic Research Program at HSE University is gratefully acknowledged (project HSE-BR-2027-008).

\subsection*{Declaration on the use of AI}
\addcontentsline{toc}{section}{Declaration on the use of AI}

AI tools (ChatGPT, DeepSeek, and the AI assistant Alice by Yandex) were used
to check the text and to refine its English style. The author remains solely
responsible for the content of the paper.

%%%%%%%%%%%%%%%%%%%%%%%%%%%%%%%%%%%%%%%%%%%%%%%%%%%%%%%%%%%

\end{document}